\documentclass[12pt,letterpaper]{article}
\usepackage[margin=1in]{geometry}
\usepackage{amsmath,amssymb,amsthm,mathtools}
\usepackage{bm}
\usepackage{float,microtype,anyfontsize}
\usepackage[numbers,sort&compress]{natbib}
\usepackage{color,graphicx}

\usepackage[colorlinks=true,allcolors=blue,hyperfootnotes=false]{hyperref}
\hypersetup{pdftitle={Sharp convergence rates for Chebyshev greedy algorithms in Sobolev spaces},
            pdfauthor={Yuwen Li and Guozhi Zhang}}
\numberwithin{equation}{section}
\numberwithin{figure}{section}
\floatstyle{ruled}
\newfloat{greedyalgorithm}{htbp}{loa}[section]
\floatname{greedyalgorithm}{Algorithm}

\newtheorem{theorem}{Theorem}[section]
\newtheorem{lemma}[theorem]{Lemma}
\newtheorem{corollary}[theorem]{Corollary}
\newtheorem{proposition}[theorem]{Proposition}
\theoremstyle{remark}
\newtheorem{remark}[theorem]{Remark}

\title{Sharp convergence rates for Chebyshev greedy algorithm in Sobolev spaces}
\author{Yuwen Li\textsuperscript{\ensuremath{\ast}}, Guozhi Zhang}
\makeatletter
\renewcommand{\maketitle}{%
  \begingroup
    \centering
    {\fontsize{20}{25}\selectfont\mdseries \@title\par}%
    \vspace{1.2em}%
    {\large \@author\par}%
    {\small School of Mathematical Sciences, Zhejiang University,\\
      866 Yuhangtang Road, Hangzhou, Zhejiang 310058, People's Republic of China\par}%
    {\footnotesize \textsuperscript{\ensuremath{\ast}}Corresponding author.\quad\textit{Email:}
      liyuwen@zju.edu.cn, gzzh@zju.edu.cn\par}%
  \endgroup
  \vspace{1.5em}%
}
\makeatother

\renewenvironment{abstract}
  {\par\hrule\vspace{0.48em}\noindent\textbf{Abstract}\par
   \vspace{0.24em}\noindent\ignorespaces}
  {\par}

\begin{document}
\maketitle

\begin{abstract}
{We establish nearly sharp convergence rates for Chebyshev greedy
algorithms in $L_p$ and Sobolev spaces for $2<p<\infty$. Our analysis
replaces the polynomial loss in existing entropy estimates by a
logarithmic one. We further construct examples showing that the
resulting bound is sharp up to the logarithmic factor. A key ingredient
of the proof is a variant of the Rademacher--Menshov maximal inequality.
We also develop a general convergence analysis for greedy minimization
of convex functionals and apply it to a residual greedy method for the
shifted $p$-Laplacian. For a fixed positive shift and sufficiently
smooth data and boundary, we prove higher-order convergence of the
greedy iterates. The rate improves with the degree of the truncated
powers used to construct boundary-adapted ridge functions.}
\end{abstract}
\vspace{0.48em}\noindent\textit{Keywords:}\hspace{0.8em}%
{Chebyshev greedy algorithm, entropy numbers, Sobolev space, convex minimization, ReLU dictionary, $p$-Laplacian.}\par
\vspace{0.96em}\hrule\vspace{0.98em}

\section{Introduction}\label{sec:intro}

Greedy algorithms are widely used for sparse nonlinear approximation, with applications to signal representation, nonparametric regression, and the numerical solution of PDEs~\cite{MallatZhang1993,BarronCohenDahmenDeVore2008,SiegelHongJinHaoXu2023,li2026some,XuXu2025}. For parametrized PDEs, greedy methods construct reduced bases by
successively selecting solution snapshots~\cite{BuffaEtAl2012}.
{The Kolmogorov widths of the solution manifold control greedy
convergence in Hilbert and Banach spaces~\cite{BinevEtAl2011,DeVorePetrovaWojtaszczyk2013,CohenDeVore2016,LiZhang2026Holomorphic}.}
In reproducing kernel Hilbert spaces, greedy selection rules choose interpolation points using the kernel power function or the current interpolation residual~\cite{DeMarchiSchabackWendland2005,SantinWenzelHaasdonk2024}. In sparse sampling recovery, dictionary elements are selected from residual evaluations at prescribed sampling points~\cite{DaiTemlyakov2024,Temlyakov2026Sampling}. Given a dictionary $\mathcal{D}$ in a Banach space $X$ and a target function $f\in X$, we consider greedy algorithms that iteratively select dictionary elements $g_i\in\mathcal{D}$ to construct an approximant of the form
\begin{equation*}
 f_n=\sum_{i=1}^n c_i g_i.
\end{equation*}
Different greedy algorithms arise from the choice of ambient space and
the rules for selecting each atom $g_i$ and combining the selected atoms
to form the approximant $f_n$~\cite{DeVoreTemlyakov1996,Temlyakov2000}. In a Hilbert space, the pure greedy algorithm (PGA) is known in signal
processing as matching pursuit~\cite{MallatZhang1993,DeVoreTemlyakov1996}. For convergence rates of pure, orthogonal, and relaxed greedy
algorithms with arbitrary dictionaries, see
\cite{DeVoreTemlyakov1996,Silnichenko2004,KlusowskiSiegel2025}. The orthogonal greedy
algorithm (OGA), also called orthogonal matching pursuit, selects an
atom with maximal residual correlation and then projects the target
onto the selected span.  For any bounded dictionary in a Hilbert space, the OGA achieves the rate $O(n^{-1/2})$ for targets of finite atomic norm~\cite{DeVoreTemlyakov1996,BarronCohenDahmenDeVore2008,SiegelXu2022}. If the entropy numbers of the closed symmetric convex hull of the
dictionary decay as $O(n^{-1/2-\alpha})$ for some $\alpha>0$, then the
OGA error decays at the same rate~\cite{SiegelXu2022}. Shallow neural network dictionaries provide examples for which the
entropy numbers of the closed symmetric convex hull exhibit this
decay~\cite{SiegelXu2024}.
A subsequent estimate bounds the OGA error directly
in terms of the entropy number of this hull~\cite{LiSiegel2024}. The related weak OGA allows a
selection score within a prescribed fraction of the maximum and
retains quantitative convergence estimates \cite{Temlyakov2000}.

The Chebyshev greedy algorithm (CGA) is a Banach-space generalization of
the OGA. It uses a norming functional to select an atom and computes
a best approximation in the span of all selected atoms. The weak CGA was developed for uniformly
smooth Banach spaces in \cite{Temlyakov2001}. If the modulus of smoothness of $X$ satisfies $\rho_X(t)\leq\gamma t^s$
for some $1<s\leq2$ (cf.~\cite[Section~1.e]{LindenstraussTzafriri1979}), then the weak CGA achieves the classical rate
$O(n^{1/s-1})$ for targets of finite atomic norm,
{provided the weakness parameters satisfy $\inf_i\alpha_i>0$.}
In particular, for $2<p<\infty$, the modulus of smoothness of $L_p$
is of power type $2$, yielding the rate $O(n^{-1/2})$. Interpolation between the ambient space and the variation space extends
these convergence rates to targets beyond the variation space, with
applications to nonparametric regression~\cite{BarronCohenDahmenDeVore2008}.
The Lebesgue-type inequalities in~\cite{Temlyakov2014} bound the error
of the weak CGA in terms of the best $m$-term approximation error and
yield nearly optimal sparse approximation for the trigonometric system
in $L_p$ with $2\leq p<\infty$.
An entropy estimate involving finite-dimensional Banach--Mazur
distances was recently established for the weak CGA
in Banach spaces~\cite{Li2025}. When the estimate is applied to $L_p$ with
$2<p<\infty$, this dependence introduces a factor of $n^{1/2-1/p}$,
which raises the question of whether this polynomial loss is necessary.

In the first part of this paper, we sharpen the entropy estimate for the
weak CGA in $L_p$. More precisely, for $2<p<\infty$, we prove that
\begin{equation}\label{eq:intro-cga}
 \left\lVert f-f_n\right\rVert_{L_p}
 \leq C_p A\left(\prod_{i=1}^n\alpha_i\right)^{-1/n}
 (1+\log(n+1))^{1-2/p}
 \varepsilon_n(\operatorname{co}(\mathcal{D}))_{L_p},
\end{equation}
{where $A:=\|f\|_{\mathcal{L}_1(\mathcal{D})}<\infty$ is the atomic norm
defined in \eqref{eq:cga-atomic-definition},} and $\alpha_1,\ldots,\alpha_n\in(0,1]$
are the weakness parameters in the selection rule \eqref{eq:cga-selection}. Compared with the previous estimate in \cite{Li2025}, the factor
$n^{1/2-1/p}$ is replaced by $(1+\log(n+1))^{1-2/p}$, while the
entropy index and the dependence on $\alpha_i$ remain the same. We also extend \eqref{eq:intro-cga} to
quotients of closed subspaces of $L_p$, including the Sobolev spaces
considered below. In addition, we construct a family of finite dictionaries for which the lower bound matches the entropy upper bound up to a logarithmic factor. Whether the logarithmic factor can be
removed remains open. We also derive a $K$-functional bound for targets
outside the variation space, following the interpolation approach
of~\cite{BarronCohenDahmenDeVore2008,Temlyakov2011}.

Greedy selection with full correction also applies to convex
optimization \cite{Temlyakov2015}. At each step, the negative derivative
of the objective at the current iterate guides the selection of a new
atom, and the objective is then minimized over the span of all selected
atoms. For results on the convergence and stability of these and related greedy
methods in convex optimization, see~\cite{Zhang2003,DeVoreTemlyakov2016,DereventsovTemlyakov2022}. Greedy methods for PDEs have been analyzed
for tensor-product dictionaries
\cite{LeBrisLelievreMaday2009,CancesEhrlacherLelievre2011} and for
shallow neural network dictionaries \cite{SiegelHongJinHaoXu2023}.
A direct application of the CGA would require a norming functional of
the unknown solution error. We therefore select each new atom using the
weak PDE residual, given by the negative energy derivative at the
current iterate, and minimize the energy over the enlarged span.
Lemma~\ref{lem:greedy-comparison} compares the objective value at
each corrected iterate with its value at any approximant of finite
atomic norm. For the squared norm, this gives the interpolation
estimate in Theorem~\ref{thm:cga-interpolation}. For a variational
energy, comparison with the exact solution gives
Corollary~\ref{cor:atomic}. Optimizing over comparison functions
instead gives the interpolation bound in
Corollary~\ref{cor:plap-interpolation} for the shifted $p$-Laplacian.

If the solution has finite atomic norm and the energy admits a local
quadratic upper bound at the corrected iterates, the energy gap is
{$O(n^{-1})$ if $\inf_i\alpha_i>0$.} This rate
agrees with Temlyakov's estimate under quadratic smoothness
\cite{Temlyakov2015}. A lower growth bound of order $r$ gives an
$O(n^{-1/r})$ solution error. {%
Theorem~\ref{thm:entropy} uses the distance of each selected atom
from the preceding span to bound $J(v_n)-J(h)$ in terms of dictionary
entropy for every $h$ of finite atomic norm.}
{We apply these results to the Dirichlet problem
\begin{equation*}
 -\operatorname{div}\bigl((\kappa^2+|\nabla u|^2)^{(p-2)/2}\nabla u\bigr)=F,
 \qquad u|_{\partial\Omega}=0,\quad \kappa\geq0.
\end{equation*}
The residual and interpolation estimates also cover the unregularized
problem $\kappa=0$.}

{The classical analyses of conforming adaptive finite
element methods (AFEMs) for the $p$-Laplacian use piecewise linear
elements~\cite{DieningKreuzer2008,BelenkiDieningKreuzer2012}.}
{Our residual greedy method applies to any compact symmetric
dictionary in the unit ball of $X=W^{1,p}_0(\Omega)$.}
At each step, the method selects an atom
using the weak residual, without elementwise error estimation, marking,
or mesh refinement.  For $2<p<\infty$ and $\kappa\geq0$,
exact selection yields the natural-distance bound
${C_p} A Q^{(p-2)/2}n^{-1/2}$ in \eqref{eq:natural-distance}
at every step $n$, where $A$ is the finite atomic norm of the solution
and $Q$ is the energy scale defined in \eqref{eq:shifted-scales}. Interpolation then extends these
estimates to solutions in intermediate spaces between $X$ and the
variation space.

{For a fixed shift $\kappa>0$, we obtain higher-order convergence
when $F$ is induced by a sufficiently smooth function $f$ and
$\partial\Omega$ is sufficiently smooth.
We multiply each $\mathrm{ReLU}^k$ ridge by a defining function $\beta$
of $\Omega$ to enforce the homogeneous Dirichlet condition.
The Besov embedding of Li and Wang~\cite{LiWang2026BesovVariation},
applied to $u/\beta$, gives a finite atomic norm for $u$.
In Theorem~\ref{thm:shifted-ridge}, we combine this fact with the entropy
estimate of Siegel and Xu~\cite{SiegelXu2024} to prove
\[
 \left\lVert u_n-u\right\rVert_{H^1_0(\Omega)}
 \lesssim n^{-1/p-(k-1+1/p)/d}.
\]
Increasing $k$ by one improves the exponent in this bound by $1/d$.
Proposition~\ref{prop:pk-ridge} gives a faster rate for a class of
separable solutions using ridges in a single direction.}

In Section~\ref{sec:cga}, we introduce a weak greedy algorithm with
full correction for convex objectives and establish the logarithmic
entropy bound for the weak CGA in $L_p$.
{%
Section~\ref{sec:cga-extensions} extends the bound to subspaces and
quotients, examines its sharpness, and derives an entropy estimate
for convex objectives and an interpolation bound for the weak CGA.
Section~\ref{sec:convergence} applies the comparison and entropy
estimates to the residual greedy method for the shifted $p$-Laplacian
and illustrates Proposition~\ref{prop:pk-ridge} numerically for $p=4$
and $\kappa=0$.}

Unless otherwise stated, $C$ denotes a positive constant independent of
the iteration index $n$ and may vary from line to line. Subscripts
indicate the parameters on which a constant may depend. When the
ambient space is $X$, we omit the subscript $X$ from the entropy
numbers.
\section{Entropy convergence of Chebyshev greedy algorithms}\label{sec:cga}
Let $(\Omega,\Sigma,\nu)$ be a measure space and let $1\leq p<\infty$.
We write $L_p(\Omega,\nu)$ for the corresponding Lebesgue space~\cite[Section~6.1]{Folland1999}, equipped with the norm
$\left\lVert f\right\rVert_{L_p(\Omega,\nu)}$.
When the domain is clear from the context, we write $L_p$ for $L_p(\Omega)$. For $1<p<\infty$, we denote the
conjugate exponent by $q=p/(p-1)$.
In this section, we derive an improved entropy-based convergence estimate
for the weak CGA in $L_p$ with $2<p<\infty$. We first give the fully corrective algorithm for a convex objective, then specialize it to norm approximation.

\subsection{Fully corrective greedy approximation}

Let $\mathcal{D}$ be a compact symmetric subset of a real Banach space $X$.
Following \cite[Section~1.1]{LiSiegel2024}, we denote its closed
symmetric convex hull by $\operatorname{co}(\mathcal{D})$.
{For $B\subset X$, we use the dyadic entropy numbers
(see~\cite{KolmogorovTikhomirov1959,CarlPietsch1977})}
\begin{equation}\label{eq:cga-entropy-definition}
\varepsilon_n(B)_X
 :=\inf\{\varepsilon>0:B\text{ is covered by }2^n
          \text{ balls of radius }\varepsilon\text{ in }X\}.
\end{equation}
The atomic norm of $f$ with respect to $\mathcal{D}$ is defined by
\begin{equation}\label{eq:cga-atomic-definition}
\left\lVert f\right\rVert_{\mathcal{L}_1(\mathcal{D})}
 :=\inf\{a>0:f\in a\operatorname{co}(\mathcal{D})\}.
\end{equation}
{The variation space $\mathcal{L}_1(\mathcal{D})$ consists of
all $f\in X$ with finite atomic norm.}

Let $J:X\to\mathbb{R}$ be convex and Fr\'echet differentiable, and
suppose it attains a minimum on each selected span. The weak Chebyshev
greedy algorithm for convex optimization \cite{Temlyakov2015,DereventsovTemlyakov2022}
uses the functional $R_i=-J'(v_i)$ to select an atom.

\begin{greedyalgorithm}[htbp]
\caption{Weak greedy selection with full correction for $J$.}\label{alg:greedy}
\textbf{Input:} $J$, the dictionary $\mathcal{D}$, and weakness parameters
$\alpha_1,\ldots,\alpha_N\in(0,1]$.
\par\smallskip
\textbf{Initialization:} set $V_0=\{0\}$ and $v_0=0$.
\par\smallskip
\textbf{For} $i=1,\ldots,N$:
\par\smallskip
\emph{Selection.} Compute $R_{i-1}=-J'(v_{i-1})$ and
$\rho_{i-1}=\sup_{g\in\mathcal{D}}|R_{i-1}(g)|$. If $\rho_{i-1}=0$, retain
$v_{i-1}$ for all subsequent indices and stop. Otherwise choose
$g_i\in\mathcal{D}$ such that
\begin{equation}\label{eq:selection}
 |R_{i-1}(g_i)|\geq\alpha_i\rho_{i-1}.
\end{equation}
\emph{Correction.} Set
\begin{equation}\label{eq:correction}
 V_i=V_{i-1}+\operatorname{span}\{g_i\},\qquad
 v_i\in\underset{v\in V_i}{\arg\min}\,J(v).
\end{equation}
\textbf{EndFor}
\par\smallskip
\textbf{Output:} $v_N$.
\end{greedyalgorithm}

Stationarity of the correction gives
\begin{equation}\label{eq:orthogonality}
 R_i|_{V_i}=0.
\end{equation}
By convexity and \eqref{eq:orthogonality}, every
$h\in\mathcal{L}_1(\mathcal{D})$ satisfies
\begin{equation}\label{eq:score}
 J(v_i)-J(h)\leq R_i(h-v_i)=R_i(h)
 \leq \left\lVert h\right\rVert_{\mathcal{L}_1(\mathcal{D})}\rho_i,
 \qquad \rho_i=\sup_{g\in\mathcal{D}}|R_i(g)|.
\end{equation}

For norm approximation, fix $f\in X$ and take
$J(v)=\left\lVert f-v\right\rVert_X^2/2$ in a uniformly smooth space.
For $r=f-v\ne0$ let $F_r$ be the norming functional, characterized by
$\left\lVert F_r\right\rVert_{X^*}=1$ and $F_r(r)=\left\lVert r\right\rVert_X$.
It is unique \cite[Proposition~1.1]{Temlyakov2015}, and
$-J'(v)=\left\lVert r\right\rVert_XF_r$. The positive factor cancels in
\eqref{eq:selection}, and minimizing $J$ gives best norm approximation.
Writing $f_i=v_i$ and $r_i=f-f_i$, we recover the weak CGA (cf. \cite{Temlyakov2000,Temlyakov2001,Li2025}),
\begin{align}
 |F_{r_{i-1}}(g_i)|
 &\geq\alpha_i\sup_{g\in\mathcal{D}}|F_{r_{i-1}}(g)|,
 \label{eq:cga-selection}\\
 f_i&\in\underset{v\in V_i}{\arg\min}\,\left\lVert f-v\right\rVert_X.
 \label{eq:cga-correction}
\end{align}
More generally, $J(v)=\phi(\left\lVert f-v\right\rVert_X)$ produces the same
selections and corrections up to an exact fit whenever $\phi$ is
convex and differentiable with $\phi'(t)>0$ for $t>0$.
Since $L_p$ is uniformly convex for $2<p<\infty$, the best approximation
over each selected finite-dimensional subspace is unique.
{For $r_i\ne0$, the first-order optimality condition gives}
\begin{equation}\label{eq:cga-annihilation}
 F_{r_i}(v)=0\qquad \text{for all } v\in V_i.
\end{equation}
{If $A:=\|f\|_{\mathcal{L}_1(\mathcal{D})}<\infty$, then
$f_i\in V_i$ and the definition of the atomic norm give}
\begin{equation}\label{eq:cga-score}
 \left\lVert r_i\right\rVert_X=F_{r_i}(f)
 \leq A\sup_{g\in\mathcal{D}}|F_{r_i}(g)|.
\end{equation}

{Write $\bar\alpha_n:=(\prod_{i=1}^n\alpha_i)^{1/n}$ for the
geometric mean of the first $n$ weakness parameters.
For $2<p<\infty$, \cite[Theorem~4.1]{Li2025} gives
\begin{equation}\label{eq:cga-previous}
\left\lVert r_n\right\rVert_{L_p}\leq C_p A\bar\alpha_n^{-1}
 n^{1/2-1/p}\varepsilon_n(\operatorname{co}(\mathcal{D}))_{L_p}.
\end{equation}
}
We shall improve this estimate by replacing the polynomial factor with
a logarithmic factor. Throughout the CGA analysis, let
$L_n=1+\log(n+1)$.

\subsection{Scalar convexity and a dyadic maximal estimate}

For $1<q<2$, let
\begin{equation}\label{eq:settings_phi_Mq}
\begin{aligned}
 \phi_q(t)&=\frac{|t|^q}{q},\qquad
 M_q(t)=\operatorname{sgn}(t)|t|^{q/2},\\
 D_{\phi_q}(b,a)&=\phi_q(b)-\phi_q(a)-\phi_q'(a)(b-a).
\end{aligned}
\end{equation}

\begin{lemma}[Scalar Bregman estimates]\label{lem:cga-scalar}
For real $a,b$ and $W\geq\max\{|a|,|b|\}$ with $W>0$,
\begin{align}
D_{\phi_q}(b,a)&\geq\frac{q-1}{2}W^{q-2}|b-a|^2,
\label{eq:cga-scalar-weight}\\
 |M_q(b)-M_q(a)|^2
&\leq\frac{8}{q-1}D_{\phi_q}(b,a).\label{eq:cga-scalar-mazur}
\end{align}
When $a=b=0$, both inequalities hold trivially.
\end{lemma}

\begin{proof}
We may assume that $\max\{|a|,|b|\}>0$. Since $q-2>-1$, the function $s\mapsto |s|^{q-2}$ is locally
integrable. Thus $\phi_q'(t)=(q-1)\int_0^t |s|^{q-2}\,ds$ is locally
absolutely continuous, with $\phi_q''(t)=(q-1)|t|^{q-2}$ for $t\ne0$. Taylor's formula with integral
remainder therefore gives
\begin{equation}\label{eq:D_phi_q}
D_{\phi_q}(b,a)
=(q-1)(b-a)^2\int_0^1(1-t)
|a+t(b-a)|^{q-2}\,\mathrm{d}t.
\end{equation}
For $W\ge\max\{|a|,|b|\}>0$, we have
$
|a+t(b-a)|
\le(1-t)|a|+t|b|\le W
$
when $0\le t\le1$.
Since $q-2<0$, it follows that
$
|a+t(b-a)|^{q-2}\ge W^{q-2}
$
for any $t\in[0,1]$. Thus \eqref{eq:D_phi_q} gives
$$
\begin{aligned}
D_{\phi_q}(b,a)
&\ge(q-1)W^{q-2}|b-a|^2
\int_0^1(1-t)\,\mathrm{d}t=\frac{q-1}{2}W^{q-2}|b-a|^2.
\end{aligned}
$$
This proves \eqref{eq:cga-scalar-weight}.

We next estimate the difference of $M_q$.
Let $M=\max\{|a|,|b|\}>0$ and put
$\alpha=q/2\in(0,1)$. If $a$ and $b$ have
the same sign, we may exchange $a$ and $b$ and use oddness
to assume $0\le a\le b=M$. Using
$1-t^\alpha\le1-t$ for $0\le t\le1$, we obtain
$$
\begin{aligned}
|M_q(b)-M_q(a)|
&=M^\alpha
\left[1-\left(\frac{a}{M}\right)^\alpha\right]\le M^\alpha\left(1-\frac{a}{M}\right)=M^{\alpha-1}|b-a|.
\end{aligned}
$$
If $a$ and $b$ have opposite signs, then
$|b-a|=|a|+|b|\ge M$, and hence
$$
\begin{aligned}
|M_q(b)-M_q(a)|
&=|b|^\alpha+|a|^\alpha\le2M^\alpha\le2M^{\alpha-1}|b-a|.
\end{aligned}
$$
Combining the two cases gives
$
|M_q(b)-M_q(a)|
\le2M^{q/2-1}|b-a|.
$
Squaring this inequality and applying
\eqref{eq:cga-scalar-weight} with $W=M$,
we conclude that
$$
\begin{aligned}
|M_q(b)-M_q(a)|^2
&\le4M^{q-2}|b-a|^2\le\frac{8}{q-1}D_{\phi_q}(b,a).
\end{aligned}
$$
This proves \eqref{eq:cga-scalar-mazur}.
\end{proof}

\begin{lemma}[Dyadic maximal estimate]\label{lem:cga-maximal}
Let ${w_0},\ldots,{w_n}\in L_2(\Omega)$ and let
$0\leq E_0\leq\cdots\leq E_n\leq1$. Suppose that, for some $B\geq0$,
\begin{equation}\label{eq:cga-interval-energy}
 \left\lVert {w_j}-{w_i}\right\rVert_{L_2(\Omega)}^2
 \leq B(E_j-E_i)
 \qquad\text{for all }0\leq i<j\leq n.
\end{equation}
Then
\begin{equation}\label{eq:cga-maximal}
\Big\|\max_{0\leq i\leq n}|{w_i}|\Big\|_{L_2(\Omega)}
 \leq \left\lVert {w_0}\right\rVert_{L_2(\Omega)}+C\sqrt{B}\,L_n,
\end{equation}
where $L_n=1+\log(n+1)$ and $C$ is an absolute constant.
The maximum is taken pointwise on $\Omega$.
\end{lemma}

\begin{proof}
The case $n=0$ is immediate, so we assume $n\ge1$. Let
$
m=\lfloor\log_2 n\rfloor+1$ and $N=2^m.
$
Then $N$ is the smallest power of two strictly greater than $n$,
and
$
2^{m-1}\le n<2^m=N\le2n.
$
Extending the sequences via ${w_i}={w_n}$ and $E_i=E_n$ for $n<i\le N$, the increment estimate~\eqref{eq:cga-interval-energy} continues to hold for all $0\le i<j\le N$.
For each dyadic length $h=2^j$, $j=0,\ldots,m-1$, define
$$
Q_h=
\left(
\sum_{k=0}^{N/h-1}
|{w_{(k+1)h}}-{w_{kh}}|^2
\right)^{1/2}.
$$
The dyadic length $h=N$ is not needed, since every index under
consideration satisfies $i\le n<N$.

Fix $1\le i\le n$ and write its binary expansion as
$
i=2^{j_1}+\cdots+2^{j_r}$ with
$m-1\ge j_1>\cdots>j_r\ge0$.
Set $s_0=0$ and $s_\ell=\sum_{t=1}^{\ell}2^{j_t}$ for $1\leq\ell\leq r$, so that $s_r=i$. Because $j_t>j_\ell$ whenever $t<\ell$, the left endpoint $s_{\ell-1}$ is an integer multiple of $2^{j_\ell}$; hence $[s_{\ell-1},s_\ell]$ is a dyadic interval of length $2^{j_\ell}$. By the definition of $Q_{2^{j_\ell}}$, we have
$|{w_{s_\ell}}-{w_{s_{\ell-1}}}|\leq Q_{2^{j_\ell}}$ almost everywhere.
Writing ${w_i}={w_0}+\sum_{\ell=1}^r ({w_{s_\ell}}-{w_{s_{\ell-1}}})$ and using that $j_1,\dots,j_r\in\{0,\dots,m-1\}$ are distinct while $Q_{2^j}\geq 0$ almost everywhere, we obtain
\[
|{w_i}|
\leq |{w_0}|+\sum_{\ell=1}^r |{w_{s_\ell}}-{w_{s_{\ell-1}}}|
\leq |{w_0}|+\sum_{j=0}^{m-1} Q_{2^j}
\qquad\text{almost everywhere}.
\]
The same bound is immediate
for $i=0$. Taking the maximum therefore yields
$$
\max_{0\le i\le n}|{w_i}|
\le |{w_0}|+\sum_{j=0}^{m-1}Q_{2^j}
$$
almost everywhere.
By the definition of $Q_h$ and the extended increment estimate, we have
$$
\begin{aligned}
\left\lVert Q_h\right\rVert_{L_2}^2
=\sum_{k=0}^{N/h-1}
\left\lVert {w_{(k+1)h}}-{w_{kh}}\right\rVert_{L_2}^2\le B.
\end{aligned}
$$
Thus $\left\lVert Q_h\right\rVert_{L_2}\le\sqrt B$ for every such $h$.
There are exactly $m$ lengths in the preceding sum, so
the triangle inequality in $L_2$ gives
$$
\begin{aligned}
\left\|\max_{0\le i\le n}|{w_i}|\right\|_{L_2}
&\le\left\lVert {w_0}\right\rVert_{L_2}
+\sum_{j=0}^{m-1}\left\lVert Q_{2^j}\right\rVert_{L_2}\le\left\lVert {w_0}\right\rVert_{L_2}+m\sqrt B.
\end{aligned}
$$
Finally, recalling $L_n=1+\log(n+1)$, with the natural
logarithm, we have
$m=\lfloor\log_2 n\rfloor+1
\le L_n/\log2.
$
This completes the proof with the explicit
absolute constant $C=1/\log2$.
\end{proof}

{%
\begin{remark}[The Rademacher--Menshov argument]\label{rem:rademacher-menshov}
Lemma~\ref{lem:cga-maximal} follows the dyadic proof of the
Rademacher--Menshov maximal inequality~\cite{Rademacher1922,Menchoff1923}.
For maximal inequalities under more general increment bounds,
see~\cite{Moricz1976}.

Li~\cite[Lemma~3.3]{Li2026MaximumMarking} uses the same dyadic
decomposition to analyze AFEM with maximum marking for Poisson's
equation. There, Galerkin orthogonality controls the increments over
disjoint intervals of iterations, yielding a bound on the sum of
squared error indicators over successive marking sets. In the proof
of Theorem~\ref{thm:cga-log}, the telescoping Bregman identity
\eqref{eq:cga-bregman-telescope} plays the role of orthogonality.
Together with Lemma~\ref{lem:cga-scalar}, it gives
\eqref{eq:cga-interval-energy} for $w_i=M_q(z_i)$ and hence the
maximal estimate \eqref{eq:cga-envelope} for the normalized dual
functionals.
\end{remark}
}

We use the same volume estimate for the CGA and for convex energies.
For a Banach space $Y$, let $\delta_{Y,n}$ be the supremum of the
Banach--Mazur distances $d_{\mathrm{BM}}(U,\ell_2^n)$ over its
$n$-dimensional subspaces $U$, with $\delta_{Y,n}=1$ if $\dim Y<n$.
Given $b_1,\ldots,b_n$ in a compact dictionary $D\subset Y$, write
$\sigma_i=\operatorname{dist}_Y(b_i,\operatorname{span}\{b_1,\ldots,b_{i-1}\})$.
By \cite[Lemma~3.1]{Li2025},
\begin{equation}\label{eq:productdistance}
 \left(\prod_{i=1}^n\sigma_i\right)^{1/n}
 \leq \delta_{Y,n}(n!\omega_n)^{1/n}
       \varepsilon_n(\operatorname{co}(D))_Y,
\end{equation}
where $\omega_n$ is the volume of the Euclidean unit ball in $\mathbb{R}^n$.
For a Hilbert space, $\delta_{Y,n}=1$.

\subsection{The logarithmic entropy bound}

The next theorem concerns the norm-approximation specialization of Algorithm~\ref{alg:greedy}. It reduces the polynomial factor in
\eqref{eq:cga-previous} from \cite{Li2025} to a logarithmic one.

\begin{theorem}[Entropy convergence in $L_p$]\label{thm:cga-log}
Let $2<p<\infty$, let $\mathcal{D}\subset L_p$ be a compact symmetric
dictionary, and {assume that $A:=\|f\|_{\mathcal{L}_1(\mathcal{D})}<\infty$.}
For the weak CGA iterates \eqref{eq:cga-selection}--\eqref{eq:cga-correction} and every $n\geq1$, we have
{%
\begin{equation}\label{eq:cga-log}
 \left\lVert f-f_n\right\rVert_{L_p}
 \leq C_p A\bar\alpha_n^{-1}
 L_n^{\,1-2/p}\varepsilon_n(\operatorname{co}(\mathcal{D}))_{L_p}.
\end{equation}
Here $C_p$ depends only on $p$.}
\end{theorem}

{Proposition~\ref{prop:cga-lower} shows that for exact selection
the uniform bound \eqref{eq:cga-log} is sharp up to the logarithmic
factor $L_n^{1-2/p}$.}

\begin{proof}
{Set $a_i=\|r_i\|_{L_p}$ for $0\leq i\leq n$. The estimate is
immediate if $a_n=0$ or $A=0$. Otherwise, since the selected spans
are nested, $a_i\geq a_n>0$ for every $i$.}
{With $q=p/(p-1)\in(1,2)$, we identify $(L_p)^*$ with
$L_q$ and define}
{\begin{equation}\label{eq:cga-normalized-dual}
 z_i=\frac{a_n|r_i|^{p-2}r_i}{a_i^p}
     =\frac{a_n}{a_i}F_{r_i},
     \qquad \text{for any } 0\le i\le n.
\end{equation}}
By the definition of the norming functional $F_{r_i}$
and the best-approximation property of $f_i$, we have
{\begin{equation}\label{eq:cga-normalization}
 \left\lVert z_i\right\rVert_{L_q}=\frac{a_n}{a_i}\le1,\qquad
 \left\langle z_i, f\right\rangle=a_n,\qquad z_i|_{V_i}=0.
\end{equation}}
Let $\Psi(z)=\left\lVert z\right\rVert_{L_q}^q/q$, with Bregman divergence
$$
D_\Psi(v,z)=\Psi(v)-\Psi(z)
-\left\langle \nabla\Psi(z), v-z\right\rangle,
$$
where $\nabla\Psi(z)=|z|^{q-2}z\in L_p$ denotes
the Fr\'echet derivative under the duality identification.
Since $(p-1)(q-1)=1$, we have
{$$
\nabla\Psi(z_i)
=\left(\frac{a_n}{a_i^p}\right)^{q-1}r_i.
$$}
For $i<j$, the functionals $z_i$ and $z_j$ agree on $f$ and both
annihilate $f_i\in V_i$ by \eqref{eq:cga-normalization}. Thus their
difference annihilates $r_i=f-f_i$, and hence also $\nabla\Psi(z_i)$.
This gives the telescoping identity for the normalized dual functionals,
\begin{equation}\label{eq:cga-bregman-telescope}
 D_\Psi(z_j,z_i)=\Psi(z_j)-\Psi(z_i).
\end{equation}
By convexity, $\Psi(z_i)$ is nondecreasing.
Let ${w_i}=M_q(z_i)$. By \eqref{eq:settings_phi_Mq},
$|M_q(t)|^2=|t|^q$, so
$\left\lVert {w_i}\right\rVert_{L_2}^2=\left\lVert z_i\right\rVert_{L_q}^q\leq 1$.
For $i<j$, applying Lemma~\ref{lem:cga-scalar} pointwise with
$a=z_i(x)$ and $b=z_j(x)$ and integrating over $\Omega$ gives
$$
\begin{aligned}
 \left\lVert {w_j}-{w_i}\right\rVert_{L_2}^2
 &\leq \frac{8}{q-1}
 \int_\Omega D_{\phi_q}\bigl(z_j(x),z_i(x)\bigr)\,\mathrm{d}\nu(x)\\
 &=\frac{8}{q-1}D_\Psi(z_j,z_i)=\frac{8}{q-1}\bigl(\Psi(z_j)-\Psi(z_i)\bigr).
\end{aligned}
$$
The first equality follows from the definition of the Bregman divergence,
since $\Psi(z)=\int_\Omega\phi_q(z(x))\,\mathrm{d}\nu(x)$ and
$\nabla\Psi(z)=\phi_q'(z)$. The second equality follows from
\eqref{eq:cga-bregman-telescope}.
Setting $E_i=q\Psi(z_i)$, we have
$0\le E_0\le\cdots\le E_n\le1$ and
$$
\left\lVert {w_j}-{w_i}\right\rVert_{L_2}^2
\le\frac8{q(q-1)}(E_j-E_i).
$$
Lemma~\ref{lem:cga-maximal} therefore yields
$$
\left\|\max_{0\le i\le n}|{w_i}|\right\|_{L_2}
\le1+C\sqrt{\frac8{q(q-1)}}L_n
\le C_qL_n.
$$
Since $|{w_i}|=|z_i|^{q/2}$, setting
$Z=\max_{0\le i\le n}|z_i|$ gives
\begin{equation}\label{eq:cga-envelope}
 \left\lVert Z\right\rVert_{L_q}
 =\left\|\max_{0\le i\le n}|{w_i}|\right\|_{L_2}^{2/q}
 \le C_qL_n^{2/q}.
\end{equation}
The $L_q$ bound \eqref{eq:cga-envelope} on the pointwise maximum
allows us to estimate all the selected atoms in one Hilbert space.
Define the multiplication operator $S:L_p\to L_2$ by
\begin{equation}\label{eq:cga-hilbert-factorization}
 Sg=Z^{(2-q)/2}g.
\end{equation}
H\"older's inequality with $(2-q)p/(p-2)=q$ and~\eqref{eq:cga-envelope} gives
\begin{equation}\label{eq:cga-multiplier}
 \left\lVert S\right\rVert_{L_p\to L_2}
 \le\left\lVert Z\right\rVert_{L_q}^{(2-q)/2}
 \le C_pL_n^{(2-q)/q}
 =C_pL_n^{1-2/p}.
\end{equation}
Let $\Omega_Z=\{x\in\Omega:Z(x)>0\}$.
For $1\le i\le n$, define
$$
h_i(x)=
\begin{cases}
(z_{i-1}(x)-z_i(x))Z(x)^{(q-2)/2},
&x\in\Omega_Z,\\
0,&x\in\Omega\setminus\Omega_Z.
\end{cases}
$$
Since $|z_{i-1}(x)|,|z_i(x)|\le Z(x)$,
applying \eqref{eq:cga-scalar-weight} pointwise
with $W=Z(x)>0$ on $\Omega_Z$ and integrating yields
$$
\begin{aligned}
\left\lVert h_i\right\rVert_{L_2}^2
&=\int_{\Omega_Z}|z_{i-1}-z_i|^2Z^{q-2}\,\mathrm{d}\nu(x)\le\frac2{q-1}D_\Psi(z_i,z_{i-1}),
\end{aligned}
$$
where the scalar Bregman divergence vanishes on
$\Omega\setminus\Omega_Z$, since $z_{i-1}=z_i=0$
there. Summing over $i$ and using
\eqref{eq:cga-bregman-telescope}, we obtain
\begin{align}
 \sum_{i=1}^n\left\lVert h_i\right\rVert_{L_2}^2
 &\le\frac2{q-1}\bigl(\Psi(z_n)-\Psi(z_0)\bigr)
 \le\frac2{q(q-1)}.
 \label{eq:cga-increment-energy}
\end{align}
For any $g\in L_p$, the definitions of $S$ and
$h_i$ yield
$
\left\langle h_i, Sg\right\rangle=\left\langle z_{i-1}-z_i, g\right\rangle,
$
where both sides vanish on $\Omega\setminus\Omega_Z$.
Since $g_i\in V_i$, we also have $\langle z_i,g_i\rangle=0$ by~\eqref{eq:cga-normalization} and thus
{\begin{equation}\label{eq:cga-diagonal}
 |\left\langle h_i, Sg_i\right\rangle|
 =|\left\langle z_{i-1}, g_i\right\rangle|
 =\frac{a_n}{a_{i-1}}|F_{r_{i-1}}(g_i)|
 \ge\alpha_i a_n/A,
\end{equation}}
where the second equality uses the definition of $z_{i-1}$ in~\eqref{eq:cga-normalized-dual} and the last inequality follows from the weak selection rule~\eqref{eq:cga-selection} and the atomic bound~\eqref{eq:cga-score}.
Since $z_{i-1}-z_i$ vanishes on $V_{i-1}$ by~\eqref{eq:cga-normalization}, we have $h_i\perp S(V_{i-1})$; combining~\eqref{eq:cga-diagonal} with this orthogonality and the Cauchy--Schwarz inequality yields
{\begin{equation}\label{eq:alphaiR_A_uperbound}
\frac{\alpha_i a_n}{A}
\le\left\lVert h_i\right\rVert_{L_2}
\operatorname{dist}_{L_2}(Sg_i,S(V_{i-1})).
\end{equation}}
Since $S$ is bounded and $\mathcal{D}$ is compact,
the transformed dictionary $S\mathcal{D}$ is compact in $L_2$.
Applying $S$ to the centers of a cover of $\operatorname{co}(\mathcal{D})$
gives a cover of the convex hull of $S\mathcal{D}$ by balls whose radii are
multiplied by $\|S\|_{L_p\to L_2}$. Since a finite union of closed
balls is closed, the same balls cover $\operatorname{co}(S\mathcal{D})$. Hence,
$$
\varepsilon_n(\operatorname{co}(S\mathcal{D}))_{L_2}
\le\left\lVert S\right\rVert_{L_p\to L_2}
\varepsilon_n(\operatorname{co}(\mathcal{D}))_{L_p}.
$$
Taking the geometric mean of \eqref{eq:alphaiR_A_uperbound} over
$i=1,\ldots,n$ and applying first the Hilbert-space volume inequality
\eqref{eq:productdistance} with $Y=L_2$ and then the above entropy bound, we obtain
$$
\begin{aligned}
{\bar\alpha_n\frac{a_n}{A}}
&\le
\left(\frac2{q(q-1)n}\right)^{1/2}
(n!\omega_n)^{1/n}\left\lVert S\right\rVert_{L_p\to L_2}
\varepsilon_n(\operatorname{co}(\mathcal{D}))_{L_p},
\end{aligned}
$$
where we have also used \eqref{eq:cga-increment-energy}.
Finally, Stirling's formula shows that $(n!\omega_n)^{1/n}/\sqrt{n}$
is bounded independently of $n$. Combining this bound with \eqref{eq:cga-multiplier} yields
\eqref{eq:cga-log} and completes the proof.
\end{proof}

\section{Extensions, sharpness, and interpolation}\label{sec:cga-extensions}

We extend Theorem~\ref{thm:cga-log} to subspaces and quotients of
$L_p$, including Sobolev spaces, and give a family of dictionaries
showing sharpness up to the logarithmic factor. We then compare the
iterates of Algorithm~\ref{alg:greedy} with finite-atomic-norm
approximants for a general objective $J$. {This comparison gives
an entropy bound for $J$ and, for the squared norm, a $K$-functional
estimate.}

\subsection{Subspaces, quotients, and Sobolev spaces}

\begin{corollary}\label{cor:cga-sobolev}
{Let $2<p<\infty$ and let $X=Y/N$ carry the quotient norm,
where $N\subseteq Y\subseteq L_p$ are closed subspaces.
For a compact symmetric dictionary $\mathcal{D}\subset X$ and
$f\in\mathcal{L}_1(\mathcal{D})$, the weak CGA iterates satisfy
\begin{equation}\label{eq:cga-quotient}
 \|f-f_n\|_X
 \leq C_p\,\bar\alpha_n^{-1}L_n^{\,1-2/p}
 \|f\|_{\mathcal{L}_1(\mathcal{D})}\,
 \varepsilon_n(\operatorname{co}(\mathcal{D})),
 \qquad n\geq1.
\end{equation}
In particular, \eqref{eq:cga-quotient} holds for $X=W^{k,p}(\Omega)$ and
$X=W^{1,p}_0(\Omega)$.}
\end{corollary}

\begin{proof}
{Set $a_i=\|r_i\|_X$ and assume $a_n>0$, since otherwise the estimate
is immediate. For each $i$, choose the representative $\widetilde r_i\in Y$
of $r_i$ with $\|\widetilde r_i\|_{L_p}=a_i$. Reflexivity ensures
existence, and strict convexity ensures uniqueness. Set
\[
 z_i=\frac{a_n|\widetilde r_i|^{p-2}\widetilde r_i}{a_i^p}\in L_q.
\]
The minimizing property of $\widetilde r_i$ gives $z_i|_N=0$. The
functional induced by $z_i$ on $Y/N$ has norm $a_n/a_i$ and takes
the value $a_n$ at $r_i$, so it equals $(a_n/a_i)F_{r_i}$.
Thus it takes the value $a_n$ at $f$ and annihilates $V_i$.
For $j>i$, it follows that
$\langle z_j-z_i,\widetilde r_i\rangle=0$. Since $\nabla\Psi(z_i)$
is a scalar multiple of $\widetilde r_i$,} the identity \eqref{eq:cga-bregman-telescope}
and all the ambient pointwise estimates remain valid.

We construct $S:Y\to L_2$ and $h_i$ as in
\eqref{eq:cga-hilbert-factorization}. They satisfy $h_i\perp S(N)$.
The map
\begin{equation*}
 \overline S:Y/N\longrightarrow H:=L_2/\overline{S(N)},\qquad
 \overline S(y+N)=Sy+\overline{S(N)}
\end{equation*}
is well-defined and bounded with $\left\lVert \overline S\right\rVert\leq\left\lVert S\right\rVert$.
The Hilbert space $H$ can be identified with $S(N)^\perp$.
The vectors $h_i$ act on $H$ with their original norms, and the
annihilation and diagonal estimates \eqref{eq:cga-diagonal} hold
with $\overline S$ in place of $S$. The final Hilbert-space argument
in Theorem~\ref{thm:cga-log} proves the quotient assertion.

{For $W^{k,p}(\Omega)$, the derivative map
$v\mapsto(D^\beta v)_{|\beta|\leq k}$ is a linear isometry into
scalar $L_p$ on a disjoint union of copies of $\Omega$.
For $W^{1,p}_0(\Omega)$, the gradient is an isometry into
$L_p(\Omega;\mathbb{R}^d)$.} This vector-valued space embeds
isometrically into scalar $L_p$ by
$a\mapsto c_p^{-1}\sum_{j=1}^d a_jG_j$, where $G_j$ are independent
standard Gaussian variables and $c_p=(\mathbb{E}|G_1|^p)^{1/p}$.
These isometric embeddings prove the Sobolev assertions.
\end{proof}

\begin{remark}[Dependence on the norm and the space]\label{rem:cga-scope}
An equivalent norm may change both atom selection and best
approximation, so Corollary~\ref{cor:cga-sobolev} concerns the stated
norms. The telescoping identity \eqref{eq:cga-bregman-telescope}
has an analogue in uniformly smooth Banach spaces. The pointwise
maximum and the common weighted Hilbert space used here rely on the
structure of $L_p$. Whether one can reduce the Banach--Mazur factor
in~\cite{Li2025} under the sole smoothness assumption
$\rho_X(t)\leq C_Xt^s$, $1<s\leq2$, remains open.
\end{remark}

\subsection{Sharpness of the entropy bound}\label{sec:sharpness}

{We construct examples for which the error after $n$ steps is
the same for every choice among tied maximizers. Both the dictionary
and the target may depend on $n$.}

{%
\begin{proposition}[Sharpness in $L_p$ and Sobolev spaces]\label{prop:cga-lower}
Let $2<p<\infty$ and let $X$ be $L_p(0,1)$, $W^{k,p}(\Omega)$
or $W^{1,p}_0(\Omega)$ as in Corollary~\ref{cor:cga-sobolev}.
For each $n\geq1$ there exist a finite symmetric dictionary
$\mathcal{D}\subset X$ of smooth, compactly supported functions of
unit $X$-norm and a target $f$ with $\|f\|_{\mathcal{L}_1(\mathcal{D})}=1$ such that
every exact CGA iterate $f_n$ satisfies
\begin{equation}\label{eq:cga-lower}
 \|f-f_n\|_X=\frac1{2\sqrt n}
 \geq\frac18\,\varepsilon_n(\operatorname{co}(\mathcal{D}))_X.
\end{equation}
Consequently, no uniform estimate of the form
$C b_n\|f\|_{\mathcal{L}_1(\mathcal{D})}
\varepsilon_n(\operatorname{co}(\mathcal{D}))_X$ can bound all exact
CGA errors in any of these spaces if $b_n\to0$.
\end{proposition}

\begin{proof}
We first cover the unit ball $B_1^{2n}$ of $\ell_1^{2n}$ by at
most $2^n$ Euclidean balls of radius $r<4/\sqrt n$.
For $n<8$, one ball of radius one suffices. For $n\geq8$, set
$m=\lfloor n/8\rfloor>n/16$ and use Maurey's empirical method
\cite{Pisier1981}. Each $x\in B_1^{2n}$ is the mean of a random
vector supported on $\{0,\pm e_1,\ldots,\pm e_{2n}\}$.
The average of $m$ independent copies has expected squared Euclidean
distance from $x$ at most $1/m$, so we may take $r=m^{-1/2}$.
The number of possible averages is at most
\[
 \binom{4n+m}{m}\leq\left(\frac{e(4n+m)}m\right)^m
 \leq(33e)^{n/8}<2^n,
\]
since $t\mapsto t\log(e(4n+t)/t)$ is increasing.

To transfer this cover to $X$, we construct a linear map that
preserves the lengths of the coordinate vectors and all possible
residuals after $n$ selections.
Choose $0<\delta<1$ so that $r/(1-\delta)\leq4/\sqrt n$.
Let $E$ be a finite $\delta$-net of the Euclidean unit sphere in
$\mathbb R^{2n}$, invariant under coordinate sign changes and containing
all $e_j$ and all $n^{-1/2}\sum_{j\in I}e_j$ with $|I|=n$.
For the uniform probability measure $\sigma$ on the sphere, rotational
invariance gives
\[
 c\int |\langle x,\omega\rangle|^p\,\mathrm{d}\sigma(\omega)
 =\|x\|_2^p,\qquad x\in\mathbb R^{2n},
\]
for some $c>0$. For $x\in E$ these identities hold simultaneously
with $\sigma$ replaced by a finitely supported probability measure.
Indeed, by Carath\'eodory's theorem the convex hull of the range of
$\omega\mapsto(|\langle x,\omega\rangle|^p)_{x\in E}$ is compact and
thus contains the mean of this map.
Averaging the discrete measure over coordinate sign changes preserves
the identities since $E$ is invariant. Denote the resulting nodes
and weights by $\omega_i$ and $w_i$, $1\leq i\leq M$.

Choose smooth functions $\varphi_i$ of unit $X$-norm with pairwise
disjoint compact supports in the domain. Since their derivatives also
have disjoint supports, in each space we have
\[
 Tx:=\sum_{i=1}^M(cw_i)^{1/p}\langle x,\omega_i\rangle\varphi_i,
 \qquad
 \|Tx\|_X^p=c\sum_{i=1}^M w_i|\langle x,\omega_i\rangle|^p.
\]
Thus $\|Tx\|_X=1$ for $x\in E$. Approximating each Euclidean unit
vector by a point of $E$ gives $\|T\|\leq1+\delta\|T\|$, hence
$\|T\|_{\ell_2^{2n}\to X}\leq(1-\delta)^{-1}$.
Since $\|Tx\|_X$ is invariant under coordinate sign changes, averaging
over signs outside $I$ gives $\|TP_Ix\|_X\leq\|Tx\|_X$, where $P_I$
is the coordinate projection onto $I$. Taking singletons gives
$\|Tx\|_X\geq\max_j|x_j|$, so $T$ is injective.

Define the dictionary and target by
\[
 \mathcal{D}=\{\pm Te_j:1\leq j\leq2n\},\qquad
 f=\frac1{2n}\sum_{j=1}^{2n}Te_j.
\]
Since $\operatorname{co}(\mathcal{D})=T(B_1^{2n})$ and $T$ is injective,
$\|f\|_{\mathcal{L}_1(\mathcal{D})}=1$. Applying $T$ to the cover gives
\[
 \varepsilon_n(\operatorname{co}(\mathcal{D}))_X
 \leq r\|T\|\leq 4/\sqrt n.
\]
Linear independence rules out an exact fit before $2n$ steps.
By \eqref{eq:cga-annihilation} and \eqref{eq:cga-score}, each of
the first $n$ selections therefore adds a new coordinate. Let $I$ index the $n$ unselected
coordinates after $n$ steps. Projecting the coefficient vector of
$f-v$ onto $I$ for any $v\in V_n$ gives
\[
 \|f-v\|_X\geq\frac1{2n}\left\|T\sum_{j\in I}e_j\right\|_X
 =\frac1{2\sqrt n},
\]
since $n^{-1/2}\sum_{j\in I}e_j\in E$. Equality holds for
$v=(2n)^{-1}\sum_{j\notin I}Te_j$, which proves \eqref{eq:cga-lower}.
\end{proof}

\begin{remark}
For exact selection, Proposition~\ref{prop:cga-lower} matches the
upper bounds in Theorem~\ref{thm:cga-log} and
Corollary~\ref{cor:cga-sobolev} up to the factor $L_n^{1-2/p}$.
Whether this logarithmic factor can be removed remains open.
\end{remark}
}

{%
\subsection{Comparison, entropy bounds, and interpolation}\label{sec:comparison}

For $h\in\mathcal{L}_1(\mathcal{D})$, write
$A_h:=\|h\|_{\mathcal{L}_1(\mathcal{D})}$.
We compare $J(v_n)$ with $J(h)$.
Keeping track of the distance from each selected atom to the
preceding span allows us to use the volume estimate
\eqref{eq:productdistance}. Write
\[
 \ell_k=\operatorname{dist}_X(g_k,V_{k-1}),\qquad
 M_{\mathcal{D}}=\sup_{g\in\mathcal{D}}\left\lVert g\right\rVert_X,\qquad
 S_n=\sum_{k=1}^n\alpha_k^2.
\]}

\begin{lemma}[Comparison on greedy spans]\label{lem:greedy-comparison}
Let $v_0,\ldots,v_n$ be the iterates of Algorithm~\ref{alg:greedy}.
Suppose that for some $L>0$ and each $v=v_{k-1}$ at which an atom
is selected,
\begin{equation}\label{eq:greedy-local-model}
 J(v+w)\leq J(v)+\left\langle J'(v), w\right\rangle+\tfrac L2\left\lVert w\right\rVert_X^2
 \qquad\text{if }\left\lVert w\right\rVert_X\leq\left\lVert J'(v)\right\rVert_{X^*}/L.
\end{equation}
{After $n$ selections with positive score, every
$h\in\mathcal{L}_1(\mathcal{D})$ satisfies
\begin{equation}\label{eq:greedy-comparison}
 J(v_n)-J(h)
 \leq 2LA_h^2
       \left(\sum_{k=1}^n\frac{\alpha_k^2}{\ell_k^2}\right)^{-1}
 \leq \frac{2LA_h^2M_{\mathcal{D}}^2}{S_n}.
\end{equation}
}
If $\rho_j=0$, then $J(v_n)\leq J(h)$ for all $n\geq j$.
In particular, the last bound holds for every $n\geq1$.
\end{lemma}

\begin{proof}
{Fix $h\in\mathcal{L}_1(\mathcal{D})$ and set $\Delta_j(h)=J(v_j)-J(h)$.
By \eqref{eq:score}, $\Delta_j(h)\leq A_h\rho_j$, which proves the assertion
at termination. Each selected atom has $\ell_k>0$ by
\eqref{eq:orthogonality} and its positive score. It suffices to
consider $\Delta_n(h)>0$. Since the spans are nested, $\Delta_j(h)\geq \Delta_n(h)$ for
$j\leq n$, so $A_h>0$.

Subtract a best approximation in $V_{k-1}$ from $g_k$ and choose the
sign of the difference $\phi_k$ so that
$s_k=R_{k-1}(\phi_k)=|R_{k-1}(g_k)|$. Then
$\left\lVert \phi_k\right\rVert_X=\ell_k$ and
\[
 \alpha_k \Delta_{k-1}(h)/A_h\leq s_k\leq\left\lVert R_{k-1}\right\rVert_{X^*}\ell_k.
\]
Thus $w=s_k\phi_k/(L\ell_k^2)$ lies in $V_k$ and satisfies the radius
condition in \eqref{eq:greedy-local-model}. Testing the correction
with $v_{k-1}+w$ gives
\[
 \Delta_{k-1}(h)-\Delta_k(h)\geq\frac{s_k^2}{2L\ell_k^2}
 \geq\frac{\alpha_k^2 \Delta_{k-1}(h)^2}{2LA_h^2\ell_k^2}.
\]
Dividing by $\Delta_{k-1}(h)\Delta_k(h)$ and using $\Delta_k(h)\le \Delta_{k-1}(h)$ yields
\[
 \frac1{\Delta_k(h)}-\frac1{\Delta_{k-1}(h)}
 \geq\frac{\alpha_k^2}{2LA_h^2\ell_k^2}.
\]
Summing over $k$ and using $\ell_k\leq M_{\mathcal{D}}$ completes the proof.}
\end{proof}

{%
\begin{theorem}[Entropy bound for convex objectives]\label{thm:entropy}
In the setting of Lemma~\ref{lem:greedy-comparison}, let
\begin{equation}\label{eq:entropy-factor}
 \eta_n=\frac{\delta_{X,n}(n!\omega_n)^{1/n}}{\sqrt n\,\bar\alpha_n}
 \varepsilon_n(\operatorname{co}(\mathcal{D}))_X.
\end{equation}
For every $h\in\mathcal{L}_1(\mathcal{D})$ and $n\geq1$,
\begin{equation}\label{eq:objective-entropy}
 J(v_n)-J(h)\leq 2LA_h^2
 \min\left\{\frac{M_{\mathcal{D}}^2}{S_n},\,\eta_n^2\right\}.
\end{equation}
\end{theorem}

\begin{proof}
For $n$ selections with positive score, the arithmetic--geometric
mean inequality and \eqref{eq:productdistance} with $b_k=g_k$ give
\[
 \left(\sum_{k=1}^n\frac{\alpha_k^2}{\ell_k^2}\right)^{-1}
 \leq\frac{1}{n\bar\alpha_n^2}\left(\prod_{k=1}^n \ell_k\right)^{2/n}
 \leq\eta_n^2.
\]
Substitution in \eqref{eq:greedy-comparison} proves the claim.
If the algorithm has stopped, Lemma~\ref{lem:greedy-comparison}
gives $J(v_n)\leq J(h)$.
\end{proof}
}

For the squared-norm objective, we use the $K$-functional
\begin{equation}\label{eq:cga-kfunctional}
 {K_{\mathcal{D}}(f,t)}
 :=\inf_{h\in\mathcal{L}_1(\mathcal{D})}
 \big\{\left\lVert f-h\right\rVert_X+t\left\lVert h\right\rVert_{\mathcal{L}_1(\mathcal{D})}\big\},
 \qquad t>0.
\end{equation}
For $0<\theta<1$, write
\begin{equation}\label{eq:cga-interpolation-space}
 \mathcal{B}_\theta(X,\mathcal{D})
 :=(X,\mathcal{L}_1(\mathcal{D}))_{\theta,\infty},\qquad
 \left\lVert f\right\rVert_{\mathcal{B}_\theta}
 :=\sup_{t>0}t^{-\theta}{K_{\mathcal{D}}(f,t)}.
\end{equation}
For earlier interpolation estimates, see
\cite{BarronCohenDahmenDeVore2008,Temlyakov2011}. The next theorem
makes the dependence on the weakness parameters explicit.

\pagebreak[2]
\begin{theorem}[$K$-functional bound for the weak CGA]
\label{thm:cga-interpolation}
Assume that there exists a constant ${L>0}$ such that, for every
$x\in X\setminus\{0\}$ and $y\in X$,
\begin{equation}\label{eq:cga-2smooth}
 \left\lVert x+y\right\rVert_X^2
 \leq \left\lVert x\right\rVert_X^2
      +2\left\lVert x\right\rVert_XF_x(y)
      +{L}\left\lVert y\right\rVert_X^2,
\end{equation}
where $F_x$ is the norming functional of $x$.
Assume ${M_{\mathcal{D}}}>0$. For every $f\in X$ and $n\geq1$, the weak CGA
iterate $f_n$ satisfies
\begin{equation}\label{eq:cga-interpolation-oracle}
 \left\lVert f-f_n\right\rVert_X
 \leq {2K_{\mathcal{D}}\!\left(f,\frac{\sqrt{L}\,M_{\mathcal{D}}}{\sqrt{S_n}}\right)}.
\end{equation}
In particular, if $0<\theta<1$ and $f\in\mathcal{B}_\theta(X,\mathcal{D})$, then
\begin{equation}\label{eq:cga-interpolation-rate}
 \left\lVert f-f_n\right\rVert_X
 \leq 2\left\lVert f\right\rVert_{\mathcal{B}_\theta}
      {\bigl(\sqrt{L}\,M_{\mathcal{D}}\bigr)^\theta} S_n^{-\theta/2}.
\end{equation}
Moreover, if $X=L_p$ with $2<p<\infty$, then we can take ${L=p-1}$.
\end{theorem}

\begin{proof}
For $J(v)=\left\lVert f-v\right\rVert_X^2/2$, convexity and
\eqref{eq:cga-2smooth} give $-J'(v)=\left\lVert f-v\right\rVert_XF_{f-v}$ when
$v\ne f$ {and yield \eqref{eq:greedy-local-model} with the same $L$.}
Lemma~\ref{lem:greedy-comparison} therefore yields, for every
$h\in\mathcal{L}_1(\mathcal{D})$,
\[
 \left\lVert f-f_n\right\rVert_X^2
 \leq \left\lVert f-h\right\rVert_X^2+
 {\frac{4L A_h^2 M_{\mathcal{D}}^2}{S_n}}.
\]
Taking square roots and the infimum over $h$ gives
{$\left\lVert f-f_n\right\rVert_X\leq K_{\mathcal{D}}(f,2t)\leq 2K_{\mathcal{D}}(f,t)$
with $t=\sqrt{L}\,M_{\mathcal{D}}/\sqrt{S_n}$.} Now
\eqref{eq:cga-interpolation-space} gives
\eqref{eq:cga-interpolation-rate}. For $X=L_p$, set $z=x+ty$ and
$\psi(t)=\left\lVert z\right\rVert_{L_p}^2/2$. For $z\ne0$, differentiation and
H\"older's inequality give
\[
 \psi''(t)\leq(p-1)\left\lVert z\right\rVert_{L_p}^{2-p}
 \int_\Omega |z|^{p-2}|y|^2\,\mathrm{d}\nu
 \leq(p-1)\left\lVert y\right\rVert_{L_p}^2.
\]
Since $\psi'$ is continuous even at a zero of $z$, integration gives
\eqref{eq:cga-2smooth} with ${L=p-1}$. See also
\cite{BallCarlenLieb1994} for sharpness.
\end{proof}

For exact selection, $S_n=n$, so the error is $O(n^{-\theta/2})$
even for targets in $\mathcal{B}_\theta(X,\mathcal{D})$ of infinite atomic norm.

\section{A residual greedy method for the \texorpdfstring{$p$}{p}-Laplacian}\label{sec:convergence}

{%
We apply the estimates of Section~\ref{sec:comparison} with $J=\mathcal{E}$.
The weak residual $\mathcal{R}(v)=-\mathcal{E}'(v)$ supplies the selection scores,
and full correction gives the Galerkin solution on each selected span.

Let $\mathcal{E}$ be a continuously Fr\'echet differentiable, coercive,
weakly lower semicontinuous, strictly convex energy on a real
reflexive Banach space $X$. Denote its minimizer by $u$ and the
iterates of Algorithm~\ref{alg:greedy} by $u_n$. Throughout this
section assume $M_{\mathcal{D}}\leq1$. Write
\[
 \Delta_n=\mathcal{E}(u_n)-\mathcal{E}(u),\qquad
 \rho_n=\sup_{g\in\mathcal{D}}|\mathcal{R}(u_n)(g)|.
\]

\begin{corollary}[Energy and residual bounds]\label{cor:atomic}
Assume that $A:=\|u\|_{\mathcal{L}_1(\mathcal{D})}<\infty$.
Then $0\leq\Delta_n\leq A\rho_n$ for every $n\geq0$.
If $\mathcal{E}$ satisfies \eqref{eq:greedy-local-model}, then for $n\geq1$,
\begin{equation}\label{eq:energy-bounds}
 \Delta_n\leq\min\left\{A\rho_n,\,
 \frac{2LA^2}{S_n},\,2LA^2\eta_n^2\right\}.
\end{equation}
For $r\geq2$ and $\mu,m>0$, each condition on the left, imposed
for every $v\in X$, gives the corresponding bound for all $n\geq0$.
\begin{equation}\label{eq:energy-to-error}
\begin{aligned}
 \mathcal{E}(v)-\mathcal{E}(u)\geq\tfrac{\mu}{r}\left\lVert v-u\right\rVert_X^r
 &\quad\Longrightarrow\quad \left\lVert u_n-u\right\rVert_X^r\leq r\Delta_n/\mu,\\
 \left\langle \mathcal{E}'(v)-\mathcal{E}'(u), v-u\right\rangle\geq m\left\lVert v-u\right\rVert_X^r
 &\quad\Longrightarrow\quad \left\lVert u_n-u\right\rVert_X^r\leq A\rho_n/m .
\end{aligned}
\end{equation}
\end{corollary}

\begin{proof}
With $h=u$, \eqref{eq:score} gives
$\Delta_n\leq\mathcal{R}(u_n)(u-u_n)\leq A\rho_n$ and
Theorem~\ref{thm:entropy} gives the two remaining bounds in
\eqref{eq:energy-bounds}. Evaluate each hypothesis in
\eqref{eq:energy-to-error} at $v=u_n$ and use $\mathcal{E}'(u)=0$.
\end{proof}
}

\subsection{The shifted \texorpdfstring{$p$}{p}-Laplacian}\label{sec:applications}

Let $\Omega\subset\mathbb{R}^d$ be a bounded Lipschitz domain,
$2<p<\infty$, $q=p/(p-1)$, $\kappa\geq0$, and
$F\in W^{-1,q}(\Omega)$.

{Define the shifted flux and its potential by
\begin{equation}\label{eq:shifted-flux}
 A_\kappa(z)=(\kappa^2+|z|^2)^{(p-2)/2}z,\qquad
 \Phi_\kappa(t)=\frac{(\kappa^2+t^2)^{p/2}-\kappa^p}{p}.
\end{equation}
}
{We consider the homogeneous Dirichlet problem
\begin{equation}\label{eq:pde}
\left\{
\begin{alignedat}{2}
 -\operatorname{div}\!\bigl(A_\kappa(\nabla u)\bigr)
 &= F
 &\qquad& \text{in }\Omega,\\[3pt]
 u
 &= 0
 && \text{on }\partial\Omega.
\end{alignedat}
\right.
\end{equation}
For each fixed $\kappa\geq0$, we denote the weak solution by $u$ and
the residual greedy iterates by $u_n$, suppressing their dependence
on $\kappa$.
At $\kappa=0$, \eqref{eq:pde} reduces to the standard
$p$-Laplacian. For $\kappa>0$ the
flux is smooth even at $z=0$, a property we use in
Section~\ref{sec:higher-order}. For finite element analyses of
problems with $p$-growth, see
\cite{BarrettLiu1993,DieningKreuzer2008,BelenkiDieningKreuzer2012}.}

Let $X=W^{1,p}_0(\Omega)$ with the norm
$\left\lVert v\right\rVert_X=\left\lVert \nabla v\right\rVert_{L_p}$. The energy and its weak residual are
\begin{equation}\label{eq:penergy}
\mathcal{E}_\kappa(v)
=\int_\Omega\Phi_\kappa(|\nabla v|)\,\mathrm{d}x
-\left\langle F, v\right\rangle,
\end{equation}
\begin{equation}\label{eq:derivative}
\mathcal{R}_\kappa(v)(w)=-\left\langle \mathcal{E}_\kappa'(v), w\right\rangle
=\left\langle F, w\right\rangle-\int_\Omega A_\kappa(\nabla v)\cdot\nabla w\,\mathrm{d}x.
\end{equation}
Coercivity and strict convexity give a unique weak solution. In
particular, $\Phi_0(t)=t^p/p$, so \eqref{eq:penergy} recovers the
unregularized energy, and $\Phi_\kappa(t)\geq t^p/p$ for every
$\kappa\geq0$. If $F=0$, the algorithm terminates at zero.
{For $F\ne0$, set
\begin{equation}\label{eq:shifted-scales}
 Q=\kappa|\Omega|^{1/p}+\|F\|_{X^*}^{1/(p-1)}.
\end{equation}
For $v=u$ or any corrected iterate $v=u_k$, testing the
corresponding variational equation with $v$ gives
\begin{equation}\label{eq:dualnorm}
 \|v\|_X^p\leq
 \int_\Omega(\kappa^2+|\nabla v|^2)^{(p-2)/2}|\nabla v|^2\,\mathrm{d}x
 =\langle F,v\rangle\leq\|F\|_{X^*}\|v\|_X.
\end{equation}
Thus $\|v\|_X\leq\|F\|_{X^*}^{1/(p-1)}$ and
$\kappa|\Omega|^{1/p}+\|v\|_X\leq Q$.
When $\kappa=0$, testing with $u$ and applying H\"older's inequality
to the weak equation give $\|F\|_{X^*}=\|u\|_X^{p-1}$, hence
$Q=\|u\|_X$.}

{Apply the standard monotonicity inequality for
$z\mapsto |z|^{p-2}z$ in $\mathbb{R}^{d+1}$~\cite[Lemma~3.6]{Bystrom2005}
to $(a,\kappa)$ and $(b,\kappa)$. Since the last component of
their difference vanishes, we obtain
\begin{equation}\label{eq:monotonicity}
\big(A_\kappa(a)-A_\kappa(b)\big)\cdot(a-b)
 \geq2^{2-p}|a-b|^p
\end{equation}
for all $a,b\in\mathbb{R}^d$ and $\kappa\geq0$. Differentiating
\eqref{eq:shifted-flux} also gives
\[
 (\kappa^2+|z|^2)^{(p-2)/2}I
 \preceq DA_\kappa(z)
 \preceq (p-1)(\kappa^2+|z|^2)^{(p-2)/2}I.
\]
Since $\mathcal{E}_\kappa'(u)=0$, integration along the
segment from $u$ to $v$ gives}
\begin{equation}\label{eq:strongconvexity}
\begin{aligned}
\mathcal{E}_\kappa(v)-\mathcal{E}_\kappa(u)&\geq\frac{2^{2-p}}p\left\lVert v-u\right\rVert_X^p,\\
\mathcal{E}_\kappa(v)-\mathcal{E}_\kappa(u)&\geq\frac{\kappa^{p-2}}2\left\lVert \nabla(v-u)\right\rVert_{L_2}^2.
\end{aligned}
\end{equation}
{%
Thus \eqref{eq:monotonicity} and \eqref{eq:strongconvexity} give both
hypotheses in \eqref{eq:energy-to-error} with $r=p$ and
$m=\mu=2^{2-p}$, uniformly in $\kappa$.}

{The upper bound on $DA_\kappa$, together with
$(\kappa^2+|z|^2)^{1/2}\leq\kappa+|z|$, Taylor's formula and
H\"older's inequality, gives}
\begin{equation}\label{eq:taylor}
\begin{aligned}
\mathcal{E}_\kappa(v+h)&\leq\mathcal{E}_\kappa(v)
  +\left\langle \mathcal{E}_\kappa'(v), h\right\rangle\\
&+\frac{p-1}{2}\big(\kappa|\Omega|^{1/p}+\left\lVert v\right\rVert_X
+\left\lVert h\right\rVert_X\big)^{p-2}\left\lVert h\right\rVert_X^2.
\end{aligned}
\end{equation}
{To apply Lemma~\ref{lem:greedy-comparison}, take
\begin{equation}\label{eq:plap-constants}
 L=(p-1)(3Q)^{p-2}.
\end{equation}
At each corrected iterate $v$, \eqref{eq:dualnorm} gives
\[
 \|\mathcal{E}_\kappa'(v)\|_{X^*}
 \leq \|F\|_{X^*}+\|A_\kappa(\nabla v)\|_{L_q}
 \leq \|F\|_{X^*}+Q^{p-1}\leq 2Q^{p-1}.
\]}
Hence $\left\lVert h\right\rVert_X\leq\left\lVert \mathcal{E}_\kappa'(v)\right\rVert_{X^*}/L$ implies
$\left\lVert h\right\rVert_X\leq2Q$. The factor in parentheses in
\eqref{eq:taylor} is then at most $3Q$, which verifies
\eqref{eq:greedy-local-model} with $J=\mathcal{E}_\kappa$.

{%
Set $e_n=u_n-u$ and take $\mathcal{E}=\mathcal{E}_\kappa$ in the
definitions of $\Delta_n$ and $\rho_n$. If
$A:=\|u\|_{\mathcal{L}_1(\mathcal{D})}<\infty$, Corollary~\ref{cor:atomic}
gives, for every $n\geq1$,
\begin{equation}\label{eq:plap-rate}
 \Delta_n\leq\min\left\{A\rho_n,\,
 2(p-1)(3Q)^{p-2} A^2\min\{S_n^{-1},\eta_n^2\}\right\}.
\end{equation}

To measure the error in the natural distance, set
$V_\kappa(z)=(\kappa^2+|z|^2)^{(p-2)/4}z$ and
\[
 d_{p,\kappa}(v,u)=
 \left\lVert V_\kappa(\nabla v)-V_\kappa(\nabla u)\right\rVert_{L_2}.
\]
For $a,b\in\mathbb{R}^d$, put $M=\kappa+|a|+|b|$. On the segment
joining $a$ and $b$, $\|DV_\kappa(z)\|\leq (p/2)M^{(p-2)/2}$.
This bound and Taylor's formula give
\[
 \begin{aligned}
 |V_\kappa(a)-V_\kappa(b)|^2
 &\lesssim_p M^{p-2}|a-b|^2\\
 &\lesssim_p \Phi_\kappa(|a|)-\Phi_\kappa(|b|)
               -A_\kappa(b)\cdot(a-b).
 \end{aligned}
\]
Indeed, on the quarter of the segment adjacent to the endpoint of
larger norm, $(\kappa^2+|z|^2)^{1/2}\gtrsim M$, so the lower bound on
$DA_\kappa$ gives the second inequality. For $a=\nabla u_n$
and $b=\nabla u$, the weak equation identifies the integral
of the last expression with $\Delta_n$.
Together with \eqref{eq:energy-to-error} and
\eqref{eq:strongconvexity}, this gives
\begin{equation}\label{eq:plap-errors}
 \begin{aligned}
 \left\lVert e_n\right\rVert_X^p
 &\leq 2^{p-2}\min\{p\Delta_n,A\rho_n\},\\
 \left\lVert \nabla e_n\right\rVert_{L_2}^2
 &\leq 2\kappa^{2-p}\Delta_n \text{ for any }\kappa>0,\\
 d_{p,\kappa}(u_n,u)^2
 &\lesssim_p\Delta_n.
 \end{aligned}
\end{equation}
If $\inf_i\alpha_i>0$, the energy gap is $O(n^{-1})$ and the
$X$-error is $O(n^{-1/p})$. At $\kappa=0$, $Q=\left\lVert u\right\rVert_X
\leq A$, giving $O(A^p/n)$ and $O(A n^{-1/p})$, respectively.
For each fixed $\kappa>0$, the $H^1_0$-error is $O(n^{-1/2})$.

The Gaussian isometry in Corollary~\ref{cor:cga-sobolev} and the
finite-dimensional $L_p$ estimate of \cite{Lewis1978,Wojtaszczyk1991}
give $\delta_{X,n}\lesssim_p n^{1/2-1/p}$. Stirling's formula in
\eqref{eq:entropy-factor} gives
$\eta_n\lesssim_p\bar\alpha_n^{-1}n^{1/2-1/p}\varepsilon_n(\operatorname{co}(\mathcal{D}))$.
Thus \eqref{eq:plap-rate}--\eqref{eq:plap-errors} yield
\begin{equation}\label{eq:natural-distance}
 \begin{aligned}
 &\max\left\{\left\lVert e_n\right\rVert_X^{p/2},
              d_{p,\kappa}(u_n,u)\right\}\\
 &\qquad\leq C_p A Q^{(p-2)/2}
 \min\left\{S_n^{-1/2},
 \bar\alpha_n^{-1}n^{1/2-1/p}\varepsilon_n(\operatorname{co}(\mathcal{D}))\right\}.
 \end{aligned}
\end{equation}
For exact selection, $S_n=n$ and $\bar\alpha_n=1$.
The factor $n^{1/2-1/p}$ comes from the Banach--Mazur distance.
The logarithmic estimate \eqref{eq:cga-log} requires selection by the
norming functional of the error, whereas here we use the PDE residual.
}

\begin{corollary}[Interpolation bound for the shifted $p$-Laplacian]
\label{cor:plap-interpolation}
Let $F\ne0$ and let $L$ be as in \eqref{eq:plap-constants}.
The solution $u$ may have infinite atomic norm. For $n\geq1$, set
$t=S_n^{-1/2}$. The iterates of Algorithm~\ref{alg:greedy} with
$J=\mathcal{E}_\kappa$ satisfy
\begin{align}
 \Delta_n &\leq 2L\,K_{\mathcal{D}}(u,t)^2,
 \label{eq:plap-interpolation-energy}\\
 \|e_n\|_X &\leq (p\,2^{p-1}L)^{1/p}K_{\mathcal{D}}(u,t)^{2/p}.
 \label{eq:plap-interpolation-norm}
\end{align}
For $\kappa>0$, one also has
\begin{equation}\label{eq:plap-interpolation-h1}
 \|\nabla e_n\|_{L_2}
 \leq 2\sqrt{L}\,\kappa^{(2-p)/2}K_{\mathcal{D}}(u,t).
\end{equation}
Consequently, if $u\in\mathcal{B}_\theta(X,\mathcal{D})$,
$0<\theta<1$, and {$\inf_i\alpha_i>0$}, the $X$ and $H^1_0$
errors decay as $O(n^{-\theta/p})$ and, when $\kappa>0$,
$O(n^{-\theta/2})$, respectively.
\end{corollary}

\begin{proof}
In the infimum defining {$K_{\mathcal{D}}(u,t)$} we may
restrict to $h\in\mathcal{L}_1(\mathcal{D})$ with
$\delta:=\left\lVert u-h\right\rVert_X\leq\left\lVert u\right\rVert_X$, since
$h=0$ gives the value $\left\lVert u\right\rVert_X$. Thus $\delta\leq Q$.
As $\mathcal{E}_\kappa'(u)=0$, \eqref{eq:taylor} and
\eqref{eq:plap-constants} give
\[
 \mathcal{E}_\kappa(h)-\mathcal{E}_\kappa(u)
 \leq \tfrac{p-1}{2}(2Q)^{p-2}\delta^2\leq \tfrac L2\delta^2.
\]
Adding \eqref{eq:greedy-comparison} with $J=\mathcal{E}_\kappa$
and $M_{\mathcal{D}}\leq1$ gives, in the notation of
Section~\ref{sec:comparison},
\[
 \Delta_n\leq \tfrac L2\delta^2+2Lt^2 A_h^2
 \leq 2L(\delta+t A_h)^2.
\]

{Taking the infimum over $h$ proves \eqref{eq:plap-interpolation-energy}.
The remaining bounds follow from \eqref{eq:strongconvexity} and
\eqref{eq:cga-interpolation-space}.}
\end{proof}

{%
\subsection{Higher-order convergence of the residual greedy algorithm}\label{sec:higher-order}

For the $p$-Laplacian with conforming $P_1$ elements, Diening and
Kreuzer~\cite{DieningKreuzer2008} proved that each AFEM iteration
contracts the sum of the energy error and the squared data oscillation.
Belenki, Diening, and Kreuzer~\cite{BelenkiDieningKreuzer2012} proved
optimal algebraic decay of the combined natural-distance error and
data oscillation in terms of the number of degrees of freedom.
To our knowledge, proving analogous rates for standard conforming
$P_k$ AFEMs with $k\geq2$ remains an open problem.

For the shifted problem, we derive higher-order convergence rates
for the weak CGA applied to $\mathcal{E}_\kappa$ from the regularity
of the load and the boundary. Let $k\geq1$ be an integer and set
$m=k+d$. Suppose
$\partial\Omega$ is of class $C^{m+1,\alpha}$ for some $0<\alpha<1$.
Choose a defining function $\beta\in C^{m+1,\alpha}(\overline\Omega)$
with $\beta>0$ in $\Omega$, $\beta=0$ and $|\nabla\beta|>0$ on
$\partial\Omega$. For $c>0$ sufficiently large, set
\begin{equation}\label{eq:full-ridge-dictionary}
 \mathcal{D}_k^\beta
 =\left\{\pm\frac{\beta(\bm{x})(\omega\cdot\bm{x}-b)_+^k}{M_k}
   :\ \omega\in\mathbb{S}^{d-1},\ |b|\leq c\right\},
\end{equation}
where $M_k$ is the maximum $X$-norm of the unscaled atoms.
Every selected span lies in $W^{1,p}_0(\Omega)$, so all iterates
satisfy the Dirichlet condition exactly.

\begin{theorem}[Higher-order convergence for smooth data]\label{thm:shifted-ridge}
Let $\kappa>0$, $2<p<\infty$, and let the load in \eqref{eq:pde}
be $\langle F,v\rangle=\int_\Omega fv\,\mathrm{d}x$ with
$f\in C^{m-1,\alpha}(\overline\Omega)$. Under the above assumptions on
$\Omega$ and $\beta$, Algorithm~\ref{alg:greedy} with
$J=\mathcal{E}_\kappa$, dictionary $\mathcal{D}_k^\beta$ and
$\inf_i\alpha_i>0$ satisfies
\begin{equation}\label{eq:shifted-ridge-rate}
 \begin{aligned}
 \left\lVert u_n-u\right\rVert_{H^1_0(\Omega)}
 +d_{p,\kappa}(u_n,u)
 &\leq C\min\{n^{-1/2},n^{-\gamma_k}\},\\
 \gamma_k&=\frac1p+\frac{k-1+1/p}{d}.
 \end{aligned}
\end{equation}
The constant $C$ is independent of $n$ but may depend on $\kappa$.
\end{theorem}

\begin{proof}
We first show that $h=u/\beta$ belongs to $B^m_{1,1}(\Omega)$.
The solution is bounded by comparison with
$\pm C(R_0^2-|\bm{x}|^2)$ for $\Omega\subset B_{R_0}(0)$ and
$2Cd\kappa^{p-2}\geq\|f\|_{L_\infty}$.
The global gradient regularity theorem of Lieberman~\cite{Lieberman1988}
then gives $u\in C^{1,\theta}(\overline\Omega)$ for some
$0<\theta<\alpha$. Since $\kappa>0$, $A_\kappa$ is smooth and
$DA_\kappa$ is uniformly elliptic on the bounded range of
$\nabla u$. Applying interior Schauder estimates to the
difference quotients of $u$ gives $C^{2,\theta}$ regularity
in $\Omega$. We can thus write the equation as
\[
 -\sum_{i,j=1}^d (DA_\kappa)_{ij}(\nabla u)
       \,\partial_{ij}u=f.
\]
The coefficients are initially $C^{0,\theta}(\overline\Omega)$.
Successive boundary Schauder estimates give
$u\in C^{m+1,\theta}(\overline\Omega)$
\cite[Chapters~6 and~8]{GilbargTrudinger2001}.
In local boundary coordinates $(y,t)$ with $t=\beta(\bm{x})$, the
zero trace gives
\[
 h(y,t)=\int_0^1\partial_t u(y,st)\,\mathrm{d}s.
\]
Thus $h\in C^{m,\theta}(\overline\Omega)\subset B^m_{1,1}(\Omega)$.
The last inclusion follows from the $O(|z|^{m+\theta})$ bound on
differences of order $m+1$ of a compactly supported H\"older extension.

For the unweighted ridge dictionary, Li and Wang's embedding
\cite[Theorem~1.1 and Corollary~2.4]{LiWang2026BesovVariation}
at $m=k+d$ gives a representation of $h$ with finite variation
norm in $W^{1,p}(\Omega)$. Multiplication by $\beta$ maps this
space continuously into $X$. Hence
\begin{equation}\label{eq:shifted-ridge-atomic}
 \left\lVert u\right\rVert_{\mathcal{L}_1(\mathcal{D}_k^\beta)}
 \lesssim M_k\left\lVert u/\beta\right\rVert_{B^{k+d}_{1,1}(\Omega)}.
\end{equation}
To estimate the entropy, write $\sigma_j(t)=t_+^j$ for $j\geq1$
and $\sigma_0(t)=\mathbf{1}_{\{t>0\}}$. With $t=\omega\cdot\bm{x}-b$,
\[
 \nabla\bigl(\beta(\bm{x})\sigma_k(t)\bigr)
 =\nabla\beta(\bm{x})\sigma_k(t)
   +k\beta(\bm{x})\omega\sigma_{k-1}(t).
\]
By \cite[Lemma~1]{SiegelXu2024}, the parameter map
$(\omega,b)\mapsto\sigma_j(\omega\cdot\bm{x}-b)$ has smoothness
$j+1/p$ in $L_p(\Omega)$. For $j=0$, a parameter change of size
$\delta$ changes the indicator only in a slab of measure $O(\delta)$.
The gradient formula therefore gives a $C^{k-1,1/p}$ parametrization
of the atoms in $X$, in particular proving compactness.
Since $X$ embeds isometrically via the gradient into
$L_p(\Omega;\mathbb{R}^d)$, it has type~$2$. The parameter space
has dimension $d$, so \cite[Theorem~4]{SiegelXu2024} yields
\begin{equation}\label{eq:full-ridge-entropy}
 \varepsilon_n(\operatorname{co}(\mathcal{D}_k^\beta))_X
 \lesssim n^{-1/2-(k-1+1/p)/d}.
\end{equation}
Since $\inf_i\alpha_i>0$, we have $S_n\gtrsim n$ and
\[
 \eta_n\lesssim n^{1/2-1/p}
 \varepsilon_n(\operatorname{co}(\mathcal{D}_k^\beta))_X
 \lesssim n^{-1/p-(k-1+1/p)/d}=n^{-\gamma_k}.
\]
With \eqref{eq:shifted-ridge-atomic}, the energy and error bounds
\eqref{eq:plap-rate}--\eqref{eq:plap-errors} now give
\eqref{eq:shifted-ridge-rate}.
\end{proof}

The entropy bound improves on $n^{-1/2}$ whenever $\gamma_k>1/2$.
For smooth $f$ and $\partial\Omega$, the theorem applies to every $k$
with a smooth defining function. The positive shift is used both
for the regularity of $u$ and for the $H^1_0$ estimate.
If $u/\beta\in B^{k+d}_{1,1}(\Omega)$ is known directly, the
same natural-distance rate holds also at $\kappa=0$.

When the quotient depends on a single coordinate, we can restrict
the dictionary to one direction and obtain a faster rate.
Let $\Omega=(0,1)^d$, $d\ge2$, and set
$\beta(\bm{x})=\prod_{j=1}^d x_j(1-x_j)$. For each $k\geq1$, define
\begin{equation}\label{eq:pk-ridge-dictionary}
 \mathcal{D}_k=\{\pm g_{k,t}/C_k:-1\le t\le1\},\qquad
 g_{k,t}(\bm{x})=\beta(\bm{x})(x_1-t)_+^k,
\end{equation}
where $C_k=\max_{-1\le t\le1}\left\lVert g_{k,t}\right\rVert_X$.
Continuity of $t\mapsto g_{k,t}$ in $X$ again gives compactness.

\begin{proposition}[Greedy rate for ridges in one direction]\label{prop:pk-ridge}
Let $2<p<\infty$ and $\kappa\geq0$. Suppose the solution of
\eqref{eq:pde} has the form $u(\bm{x})=\beta(\bm{x})h(x_1)$ with
$h\in W^{k+1,1}(0,1)$. Then $u$ has finite $\mathcal{D}_k$-atomic
norm, and exact residual greedy selection from $\mathcal{D}_k$ gives
\[
 d_{p,\kappa}(u_n,u)=O\bigl(n^{-(k-1/2+1/p)}\bigr).
\]
\end{proposition}

\begin{proof}
Taylor's formula gives
\[
 h(s)=P(s)+\frac{1}{k!}\int_0^1(s-t)_+^k h^{(k+1)}(t)\,\mathrm{d}t,
 \qquad \deg P\leq k.
\]
For $k+1$ distinct $t_i\in[-1,0]$, the functions
$(s-t_i)_+^k=(s-t_i)^k$ form a basis for these polynomials on
$I=(0,1)$ by the Vandermonde determinant formula. The integral has
finite coefficient mass $\|h^{(k+1)}\|_{L_1(I)}/k!$. Multiplication
by $\beta$ therefore gives $u\in\mathcal{L}_1(\mathcal{D}_k)$.

Let $\mathcal{A}_k=\{\pm(s-t)_+^k:-1\le t\le1\}$ in $W^{1,p}(I)$.
For $1/(k+1/p)<\tau<1$, the converse embedding of Li and Wang
\cite[Theorem~1.3 and Corollary~2.4]{LiWang2026BesovVariation} yields
\[
 \sup_{v\in\operatorname{co}(\mathcal{A}_k)}
 \left\lVert v\right\rVert_{B_{\tau,2}^{k+1}(I)}\lesssim_{k,\tau}1.
\]
Since $k>1/\tau-1/p$, the embedding
$B_{\tau,2}^{k+1}(I)\hookrightarrow B_{p,2}^{1}(I)$ has entropy
numbers of order $n^{-k}$
\cite[Remark~2.15]{GoncalvesHaroskeSkrzypczak2021Compact}.
Also $B_{p,2}^{1}(I)\hookrightarrow W^{1,p}(I)$ for $p>2$.
By the product rule, $Tv=\beta(\bm{x})v(x_1)/C_k$ defines a bounded
map from $W^{1,p}(I)$ to $X$. Applying $T$ to covers of
$\operatorname{co}(\mathcal{A}_k)$ gives
\begin{equation}\label{eq:entropy_D_k}
 \varepsilon_n(\operatorname{co}(\mathcal{D}_k))_X
 \leq\|T\|\varepsilon_n(\operatorname{co}(\mathcal{A}_k))_{W^{1,p}(I)}
 \lesssim_{d,p,k}n^{-k}.
\end{equation}
The asserted rate follows from \eqref{eq:natural-distance}.
\end{proof}
}

{%
\begin{remark}[Numerical illustration]\label{rem:ridge-experiment}
Take $p=4$ and $\kappa=0$ on $\Omega=(0,1)^2$. We prescribe
\[
 u(x,y)=x(1-x)y(1-y)e^x,\qquad
 \langle F,v\rangle=\int_\Omega |\nabla u|^2\nabla u\cdot\nabla v\,\mathrm{d}x\,\mathrm{d}y.
\]
Since $u/\beta=e^x$, Proposition~\ref{prop:pk-ridge} applies for every
integer $k\geq1$. For exact selection from \eqref{eq:pk-ridge-dictionary},
it gives
\[
 d_n:=d_{4,0}(u_n,u)=O\bigl(n^{-(k-1/4)}\bigr).
\]

For each $k=1,2,3,4$, we compute 64 residual greedy iterates.
The common normalization $C_k$ leaves the choice of $t$ unchanged.
We approximate the signed residual on $\beta(x,y)(x-t)_+^k$ by a
piecewise polynomial in $t\in[-1,1]$. At each step, we compare its
absolute value at the endpoints and stationary points of each piece,
then minimize $\mathcal{E}_0$ over the enlarged span. Increasing the
Gauss--Legendre quadrature order from 32 to 48 changes each $d_n$ by
less than $2\times10^{-6}$ in relative terms.

\begin{figure}[H]
\centering
\includegraphics[width=\linewidth]{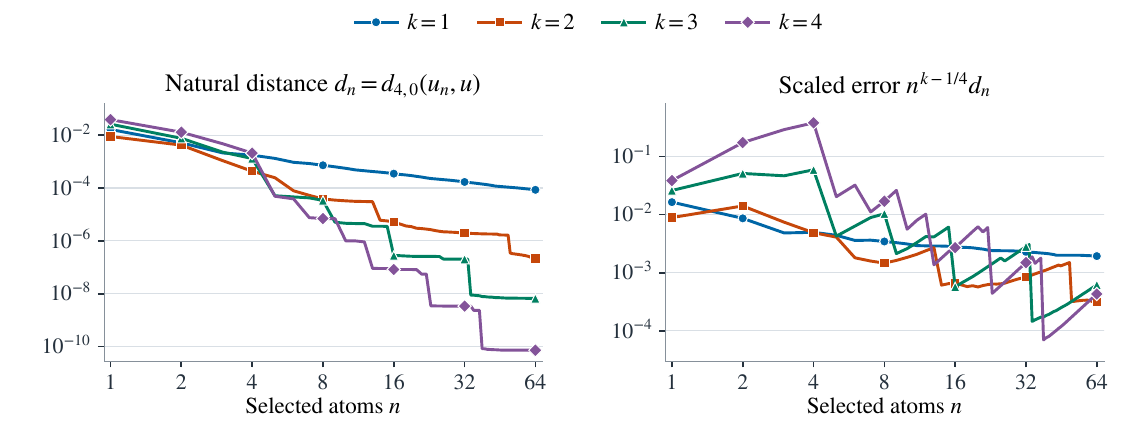}
\caption{Greedy approximation of $u=\beta e^x$ for $p=4$ and
$\kappa=0$. The right panel scales the natural distance by the power
of $n$ in Proposition~\ref{prop:pk-ridge}.}
\label{fig:ridge-convergence}
\end{figure}

In Figure~\ref{fig:ridge-convergence}, the natural distance after 64
steps decreases from $8.54\times10^{-5}$ for $k=1$ to
$7.25\times10^{-11}$ for $k=4$. For each $k$, the scaled error
$n^{k-1/4}d_n$ is smaller at step~64 than at step~8. The right panel
also shows why slopes fitted over short intervals depend strongly on
the endpoints. For $k=3$, for example, a single selection at step 34
reduces $d_n$ from $2.04\times10^{-7}$ to $8.90\times10^{-9}$.
\end{remark}
}

\medskip
{\noindent\textit{Funding.} This work was supported by the
National Natural Science Foundation of China under grant number~12471346.\par}

\bibliographystyle{plainnat}
\bibliography{r}

\end{document}